\documentclass[11pt,letterpaper,twoside]{article}

\usepackage[utf8]{inputenc}
\usepackage[
  letterpaper,
  left=1in,
  right=1in,
  top=1in,
  bottom=1in
]{geometry}
\usepackage{amsmath,amscd,amsbsy,amssymb,amsfonts,amsthm}
\usepackage{mathtools,mathrsfs,eufrak,eucal}
\usepackage{microtype}
\usepackage{xparse}
\usepackage[dvipsnames]{xcolor}

\usepackage[all,cmtip]{xy}
\usepackage{tikz,tikz-cd}
\usetikzlibrary{matrix,arrows}
\IfFileExists{quiver.sty}{\usepackage{quiver}}{}
\IfFileExists{stmaryrd.sty}{\usepackage{stmaryrd}}{}
\usepackage{graphicx,pdflscape}
\usepackage{array,tabularx,booktabs}
\usepackage{epigraph,todonotes}
\usepackage{caption}
\usepackage{cellspace}
\usepackage[shortlabels]{enumitem}
\setenumerate{label=(\arabic*)}
\definecolor{todo}{rgb}{1,0,0}
\definecolor{conditional}{rgb}{0,1,0}
\definecolor{e-mail}{rgb}{0,.40,.80}
\definecolor{reference}{rgb}{.20,.60,.22}
\definecolor{mrnumber}{rgb}{.80,.40,0}
\definecolor{citation}{rgb}{0,.40,.80}
\colorlet{DefColor}{black}
\colorlet{dark-red}{todo}
\colorlet{dark-blue}{citation}
\colorlet{dark-green}{reference}

\usepackage[
  pdfencoding=auto,
  psdextra,
  pdfstartview=FitH,
  colorlinks=true,
  linkcolor=reference,
  citecolor=RedOrange,
  urlcolor=e-mail,
  backref
]{hyperref}

\usepackage[nameinlink,capitalize,noabbrev]{cleveref}
\usepackage{fancyhdr}
\makeatletter
\newcommand{\aliasthmcounter}[1]{%
  \expandafter\let\csname c@#1\endcsname\c@thm
  \expandafter\def\csname the#1\endcsname{\thethm}%
  \expandafter\def\csname theH#1\endcsname{\theHthm}}
\makeatother
\theoremstyle{plain}
\newtheorem{thm}{Theorem}[section]
\providecommand{\theHthm}{\theHsection.\arabic{thm}}
\newtheorem{theorem}{Theorem}\aliasthmcounter{theorem}
\newtheorem{cor}{Corollary}\aliasthmcounter{cor}
\aliasthmcounter{corollary}
\newtheorem{prop}{Proposition}\aliasthmcounter{prop}
\aliasthmcounter{proposition}
\aliasthmcounter{lem}
\newtheorem{lemma}{Lemma}\aliasthmcounter{lemma}
\newtheorem{conj}{Conjecture}\aliasthmcounter{conj}
\newtheorem{introthm}{Theorem}

\newtheorem*{thm*}{Theorem}
\newtheorem*{cor*}{Corollary}

\theoremstyle{definition}
\newtheorem{defn}{Definition}\aliasthmcounter{defn}
\aliasthmcounter{definition}
\newtheorem{con}{Construction}\aliasthmcounter{con}
\aliasthmcounter{assu}
\newtheorem{example}{Example}\aliasthmcounter{example}
\aliasthmcounter{exmps}
\newtheorem{notation}{Notation}\aliasthmcounter{notation}
\aliasthmcounter{claim}
\aliasthmcounter{question}
\aliasthmcounter{exercise}
\aliasthmcounter{rem}
\newtheorem{remark}{Remark}\aliasthmcounter{remark}
\aliasthmcounter{conv}

\crefname{thm}{Theorem}{Theorems}\Crefname{thm}{Theorem}{Theorems}
\crefname{theorem}{Theorem}{Theorems}\Crefname{theorem}{Theorem}{Theorems}
\crefname{cor}{Corollary}{Corollaries}\Crefname{cor}{Corollary}{Corollaries}
\crefname{corollary}{Corollary}{Corollaries}\Crefname{corollary}{Corollary}{Corollaries}
\crefname{prop}{Proposition}{Propositions}\Crefname{prop}{Proposition}{Propositions}
\crefname{proposition}{Proposition}{Propositions}\Crefname{proposition}{Proposition}{Propositions}
\crefname{lem}{Lemma}{Lemmas}\Crefname{lem}{Lemma}{Lemmas}
\crefname{lemma}{Lemma}{Lemmas}\Crefname{lemma}{Lemma}{Lemmas}
\crefname{conj}{Conjecture}{Conjectures}\Crefname{conj}{Conjecture}{Conjectures}
\crefname{defn}{Definition}{Definitions}\Crefname{defn}{Definition}{Definitions}
\crefname{definition}{Definition}{Definitions}\Crefname{definition}{Definition}{Definitions}
\crefname{con}{Construction}{Constructions}\Crefname{con}{Construction}{Constructions}
\crefname{assu}{Assumption}{Assumptions}\Crefname{assu}{Assumption}{Assumptions}
\crefname{example}{Example}{Examples}\Crefname{example}{Example}{Examples}
\crefname{exmps}{Examples}{Examples}\Crefname{exmps}{Examples}{Examples}
\crefname{notation}{Notation}{Notations}\Crefname{notation}{Notation}{Notations}
\crefname{claim}{Claim}{Claims}\Crefname{claim}{Claim}{Claims}
\crefname{question}{Question}{Questions}\Crefname{question}{Question}{Questions}
\crefname{exercise}{Exercise}{Exercises}\Crefname{exercise}{Exercise}{Exercises}
\crefname{rem}{Remark}{Remarks}\Crefname{rem}{Remark}{Remarks}
\crefname{remark}{Remark}{Remarks}\Crefname{remark}{Remark}{Remarks}
\crefname{conv}{Convention}{Conventions}\Crefname{conv}{Convention}{Conventions}
\crefname{introthm}{Theorem}{Theorems}\Crefname{introthm}{Theorem}{Theorems}

\RequirePackage{xcolor}
\RequirePackage{tikz}
\IfFileExists{stmaryrd.sty}{\RequirePackage{stmaryrd}}{}

\newcommand{\loccit}{\textit{loc.\@\,cit.}}

\newcommand{\newterm}[1]{%
  \ifmmode
    \textcolor{dark-blue}{#1}%
  \else
    \emph{\textcolor{dark-blue}{#1}}%
  \fi
}

\newcommand\simarrow{%
  \stackrel{\sim}{\smash{\longrightarrow}\rule{0pt}{0.4ex}}%
}

\newcommand{\bigcoprod}{\coprod}
\newcommand{\implicates}{\rightsquigarrow}

\newcommand{\Z}{\mathbf{Z}}
\newcommand{\Q}{\mathbf{Q}}

\newcommand{\N}{\mathbf{N}}

\newcommand{\ZF}{\mathsf{ZF}}

\newcommand{\defeq}{\coloneqq}%
\newcommand{\condimp}[2]{\ensuremath{(#1)\Rightarrow(#2)}}
\newcommand{\condiff}[2]{\ensuremath{(#1)\Leftrightarrow(#2)}}

\newcommand{\sing}{\mathrm{sing}}

\newcommand{\id}{\mathrm{id}}

\newcommand{\Div}{\mathrm{Div}}

\NewDocumentCommand{\AC}{g}{%
  \ensuremath{%
    \IfNoValueTF{#1}
      {\mathsf{AC}}
      {#1 \text{-} \mathsf{AC}}%
  }%
}

\newsavebox{\sqbox}

\renewcommand{\leq}{\leqslant}

\title{
    Nielsen-Schreier implies choice\\
    \vspace{7pt}
    \large \textit{on the occasion of the centenary of the Nielsen-Schreier theorem}
    \vspace{4pt}
}
\author{M.\,A. Niemiro}
\date{}
\newcommand{\coverfigure}{cezanne2}

\begin{document}

\maketitle

\vspace{-1.5em}

\begin{abstract}
    In Zermelo-Fraenkel set theory, a set $X$ regarded as a discrete space may possess nontrivial first cohomology. Building on the work of Blass and Diaconescu, we develop elementary techniques to quantify the axiom of choice in $H^1$ and ``embed" choice problems into an algebro-topological context. We apply this perspective to settle two old problems. First, we prove that abelian cohomology effectively measures choice over $X$: the vanishing $H^1(X;A) =0 $ for all abelian groups $A$ is equivalent to (1) the axiom of choice over $X$ and (2) the projectivity of the abelian group $\Z[X]$. This disproves a conjecture of Blass and recovers his characterizations of choice. Second, we prove that the Nielsen-Schreier theorem (that every subgroup of a free group is free) implies abelian vanishing, hence the axiom of choice. This settles an open problem dating back to 1930.
\end{abstract}\vspace{4pt}

\begin{center}
    \begin{minipage}{0.67\textwidth}
        \centering
        \includegraphics[
            width=\linewidth,
            height=1\textheight,
            keepaspectratio
        ]{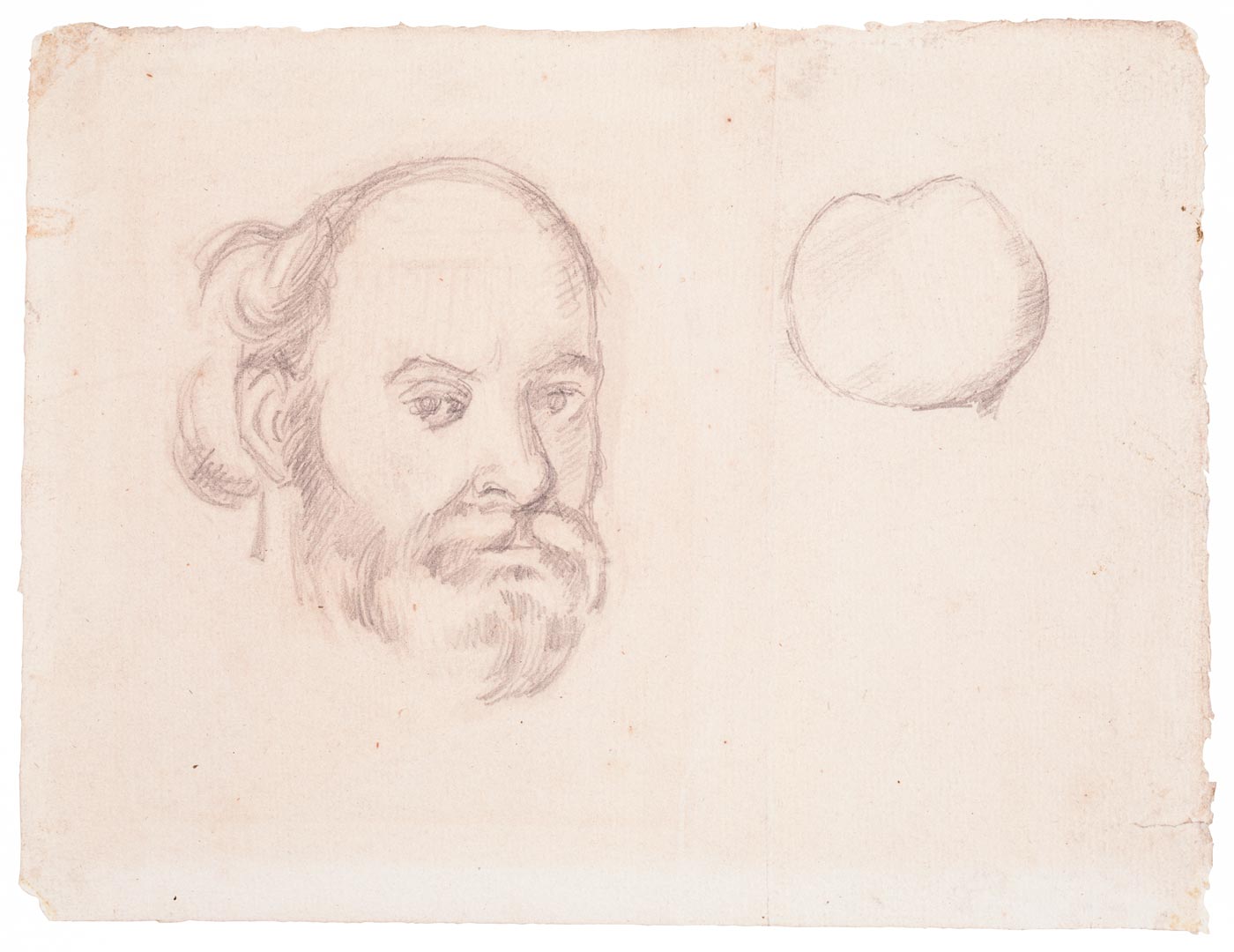}
        \captionsetup{font=small,justification=centering,singlelinecheck=false}
        \captionof*{figure}{%
    Paul C\'ezanne, \textit{Self-Portrait and Apple}.
    \\Collection and image:
    \href{https://collection.cincinnatiartmuseum.org/objects/117804/selfportrait-and-apple}
         {Cincinnati Art Museum}.%
}
    \end{minipage}
\end{center}

\newpage

\tableofcontents

\newpage

\section{Introduction}

The \textit{axiom of choice} states that every surjection of sets $p : Y \twoheadrightarrow X$ admits a section. Lifting problems such as the construction of sections are effectively described by cohomological invariants, so one might ask how choice takes shape in the eyes of cohomology. This point of view was first observed by Diaconescu \cite{Diaconescu1975Cohomology} and subsequently developed by Blass \cite{Blass1983Cohomology}. The present work was strongly inspired by \textit{loc. cit.} and should be viewed as a natural continuation of his program. The basic question is,
\begin{equation*}
    \text{can we effectively quantify the axiom of choice in cohomology?}
\end{equation*}

\noindent There is an amusing obstacle to this proposal, as observed in \loccit: singular cohomology's exactness properties depend upon the axiom of choice. To see this, consider three familiar properties of $H^\bullet_{\text{sing}}$:
\begin{enumerate}
    \itemsep0em
    \item[\textsc{(a)}] If a space $X$ is discrete, then $H^0_{\sing}(X;G) = G^X$.
    \item[\textsc{(b)}] If a space $X$ is discrete, then it is \textit{cohomologically discrete}: $H^i_{\sing}(X;G) = 0$ for any $i > 0$ and coefficient system $G$.
    \item[\textsc{(c)}] For any space $X$, a short exact sequence of abelian groups $0 \to A \to B \to C \to 0$ induces a long exact sequence in singular cohomology 
    \[
        0 \to H^0_{\sing}(X;A) \to H^0_{\sing}(X;B) \to H^0_{\sing}(X;C) \to H^1_{\sing}(X;A) \to \cdots.
    \]
\end{enumerate}

Properties \textsc{(a)} and \textsc{(b)} are provable in $\ZF$. However, for a discrete space $X$, the exactness provided by \textsc{(c)} at $H^0_{\sing}(X;C)$ implies that any function $f:X \to C$ lifts along $B \twoheadrightarrow C$. This is a choice assertion, and by varying the short exact sequence and function $f$, one recovers the full axiom of choice (by \cref{intro_abelian_detection}). We therefore cannot enjoy the exactness properties of $H^\bullet_\sing$ without outright assuming choice. On the basis that cohomology theories should have exactness properties, we reject singular cohomology.\footnote{In principle, much of our work here could be reformulated as an analysis of the cohomology of the ``phony long exact sequence in cohomology."}

\vspace{6pt}

On the other hand, the theory of $G$-torsors over $X$ provides a more reliable presentation of its low-degree cohomology. Consider
\[
    H^0(X;G) \defeq G^X \quad \text{and} \quad H^1(X;G) \defeq \{ \text{$G$-torsors over $X$}\} \, / \, \text{isomorphism}.
\]
These possess the expected exactness properties \textit{independent of choice}. Reasoning as above, however, this independence comes at the cost of the cohomological discreteness of sets. Blass proved that $H^1$ effectively measures choice.

\begin{thm}[{\cite[Theorems~1 and 3]{Blass1983Cohomology}}]\label{thm_blass}
    For a fixed set $X$, the vanishing $H^1(X;G) = 0$ for all groups $G$ is equivalent to the axiom of $X$-indexed choice: every surjection $p:Y \twoheadrightarrow X$ splits. Varying the set $X$, we find the axiom of choice equivalent to the vanishing $H^1(X;G) = 0$ for all sets $X$ and groups $G$. In fact, globally, the axiom of choice is equivalent to the vanishing $H^1(X;A) = 0$ for all sets $X$ and abelian groups $A$.
\end{thm}

Blass conjectured, however, that abelian $H^1$ does not detect choice over $X$. We shall deploy some ideas from algebraic topology to systematically explain how it does, in particular recovering the above theorems. We will then use this perspective to prove that the Nielsen-Schreier theorem (that every subgroup of a free group is free) implies abelian vanishing, hence the axiom of choice.

\subsection{Summary of work.}

Let us call a surjection $p:Y \twoheadrightarrow X$ a \textit{choice problem}. In the study of choice principles, one is generally concerned with the cardinality of the indexing base $X$, the cardinality of each fiber $Y_x$, and the cardinality of the desired subset of each fiber. Moreover, one seeks to account for interactions between choice problems or extra structure on $X$, $Y_x$, or the subsets. The resulting picture is sensitive.

\begin{example}\label{example_uno}
    Ordinary choice regards solutions to $p$ as sections, i.e. a choice of point from each fiber. However, we might ask for ``other types" of solutions to the problem $p$, such as nonempty finite subsets or an ordering of each fiber. The former is weaker and the latter is not directly comparable. Yet together, they encode a full solution to $p$: nonempty ordered finite subsets determine a point, for example, by taking minima or maxima.
\end{example}

In \cref{section2}, we relate choice problems to torsors and cohomology as a means of organizing choice phenomena. This occurs by associating to a choice problem $p$ its \textit{choice torsor} and in particular its \textit{choice class}
\[
    p \longmapsto c_p \in H^1(X;G_p),
\]
where $G_p$ is certain group constructed from $p$. This class represents the solvability of $p$, in particular it vanishes if and only if $p$ has a solution. Moreover, it invites the tools of algebraic topology. There is already much to be observed by changing coefficients, and in \cref{subsec_linearchoice} we consider an abelianized variant of $c_p$ called its \textit{linear choice class}
\[
    p \longmapsto \alpha_p \in H^1(X; A_p).
\]
This class represents an altogether different choice problem, namely the moduli $\Div^1_p \twoheadrightarrow X$ of \textit{degree one integral divisors}\footnote{An \textit{integral divisor} on a set $S$ refers to a $\Z$-linear combination of its points and its \textit{degree} is the sum of its coefficients.} on the fibers of $p$. In particular, $\alpha_p$ vanishes if and only if one may choose such a divisor on each fiber of $p$. A section to $p$ tautologically determines a section to $\Div^1_p$, reflecting the fact that $c_p = 0$ implies $\alpha_p=0$. One might say that the choice problem $\Div^1_p$ is \textit{implicated} by $p$, a relation we abstract and study in \cref{subsec_implicated_choice}.

\vspace{6pt}

If $\alpha_p = 0$, then one may choose degree one divisors and consider their positive supports. This selects certain nonempty finite subsets of the fibers of $p$, but these are not generally singletons, and $\alpha_p = 0$ does not generally detect solvability. However, \textit{provided} the choice of degree one divisors, we will construct a ``secondary" class $\alpha_q$ in abelian cohomology that detects orderings of their supports. We obtain this by an analysis of \textit{reductions of structure groups} (\cref{subsec_symmetries}) and a surprising rigidity lemma (\cref{rigidity}). In effect, we realize \cref{example_uno} within the abelian cohomology of the base, and we can in particular solve $p$ by killing it entirely.

\begin{introthm}[\cref{thmabeliandetection}]\label{intro_abelian_detection}
    For a given set $X$, the following are equivalent over $\ZF$.
    \begin{enumerate}
        \itemsep0em
        \item The axiom of $X$-indexed choice: every surjection $p:Y \twoheadrightarrow X$ admits a section.
        \item $H^1(X;A) = 0$ for every abelian group $A$.
        \item The free abelian group $\Z[X]$ is projective.
    \end{enumerate}
\end{introthm}

We conjecture that the ``second order" nature of this abelian obstruction to solvability is minimal. Precisely, solvability of $p$ is equivalent to the vanishing of $\alpha_{q_D}$ for some solution $D$ to the auxiliary choice problem $\Div^1_p$, but we expect that no abelian invariant constructed uniformly from $p$ alone can detect solvability for all choice problems $p$. This would explain why the proof of global detection in \cite[p.~264]{Blass1983Cohomology} does not localize, as it accessed dependent choices by changing the base.

\begin{conj}\label{intro_conj_depth}
There is no definable\footnote{That is, $p \mapsto Z(p)$ is given by a formula $\varphi(p,Z)$ of set theory with no free variables other than $p$ and $Z$, such that $\ZF$ proves that every choice problem $p$ has exactly one $Z$ with $\varphi(p,Z)$, and $Z(p)$ denotes $Z$.} construction $p \mapsto Z(p)$ such that $\ZF$ proves, for every choice problem $p : Y \twoheadrightarrow X$, that $Z(p)$ is a surjection onto $X$ and that $\alpha_{Z(p)} = 0$ implies $c_p = 0$.
\end{conj}

In \cref{section4}, we explain how abelian detection creates an angle to answer an old question. We will take advantage of the ordering on free words to \textit{read} them, up to the discrepancy of choosing a basis of a certain subgroup of a free group, which manifests as conjugate readings. This conjugation is invisible to abelian groups, whence a chosen basis determines a divisor, and we will find that this kills linear choice classes. Abelian detection then provides the new direction of the following (in fact, we prove a stronger claim, c.f. \cref{rem_ns}).

\begin{introthm}[\cref{thm_NS}]\label{intro_NS}
    Over $\ZF$, the Nielsen-Schreier theorem (that every subgroup of a free group is free) is equivalent to the axiom of choice.
\end{introthm}

We also take the opportunity to consider the natural question of relating $\alpha_p$ to other choice principles. By forming a divisor's positive support, the vanishing of $\alpha_p$ permits the choice of \textit{certain} nonempty finite subsets of fibers, hence $\alpha_p$ should be related to the \textit{multiple choice problem} $\mathrm{MC}_p \twoheadrightarrow X$ for $p$. This is the problem of choosing nonempty finite subsets of its fibers. If $p$ is 2-to-1, then positive supports amount to choices of points, so they immediately determine full choice for $p$, in particular multiple choice. However, these differ in general (c.f. \cref{ladder} and \cref{ladder_goes_one_way}). Cohomology can express this precisely.

\begin{introthm}[\cref{rational_detects} and \cref{local_detects}]\label{intro_rational_local}
    The rational choice class $\alpha_p \otimes \Q \in H^1(X; A_p \otimes \Q)$ represents the multiple choice problem $\mathrm{MC}_p \twoheadrightarrow X$. In particular, it vanishes if and only if one may choose a nonempty finite subset of each fiber of $p$. Similarly, for any prime $\ell$, the $\ell$-local choice class $\alpha_p \otimes \Z_{(\ell)}$ represents the coprime-to-$\ell$ multiple choice problem for $p$. In particular, it vanishes if and only if one may choose a nonempty finite subset of each fiber of $p$ whose size is coprime to $\ell$.
\end{introthm}

\begin{remark}\label{rem_forthcoming}
    In forthcoming work, we will provide a systematic and homotopical account of the relation between choice problems, torsors, and cohomology. We omit that story here because it goes well beyond what is necessary to state and prove \cref{intro_abelian_detection}, \cref{intro_NS}, and \cref{intro_rational_local}. However, we point out that the surprising rigidity lemma (\cref{rigidity}) was only formulated based on predictions made by this perspective.
\end{remark}

\subsection{Historical notes.}

In 1921, Nielsen proved that every finitely generated subgroup of a free group is free \cite{Nielsen1921Regning}. Schreier removed the finiteness hypothesis in his Habilitationsschrift \textit{Die Untergruppen der freien Gruppen}, for which he was awarded his habilitation on December 1, 1926 \cite{MacTutorSchreier} by the University of Hamburg. The full Nielsen-Schreier theorem turns one hundred on December 1, 2026 and this paper is offered on the occasion.

\vspace{7pt}

In 1930, Levi gave a simpler proof of Nielsen-Schreier and pointed out the known proofs' dependency on the axiom of choice \cite{Levi1930Untergruppen}. Every proof demonstrated since invokes choice in some form, c.f. \cite[\S 1.2.3]{LintonNybergBrodda2025History} for a brief account. There has been much work investigating the converse, for example: L\"auchli showed that some choice is necessary, in particular constructing a permutation model in which the theorem fails \cite{Lauchli1962Auswahlaxiom}; Howard proved that the Nielsen-Schreier theorem implies the axiom of \textit{finite} choice \cite{Howard1985Subgroups}; and Kleppmann gave a shorter proof of Howard's theorem \cite{kleppmann2015free}. The full axiom of choice was known to follow only from various strengthened forms of Nielsen-Schreier, for example \cite{Howard1985Subgroups} derives choice assuming the choice of bases with the \textit{Nielsen property}, \cite{Howard1987Level} derives choice given \textit{level} bases, and \cite{kleppmann2015free,Kleppmann2015Nielsen} derive choice given reduced bases.

\subsection{Acknowledgements.}

The author would like to thank Sacha Goldman, Lucas Piessevaux, and Florian Riedel for helpful discussions and feedback on drafts of this paper. The author would also like to thank Anish Chedalavada and Philippe Vollmuth for encouraging discussions related to this paper.

\subsubsection*{AI Statement.} The author claims responsibility for the writing and ideas of this paper. An LLM was used for proofreading and literature searches, especially for navigating the logic and set theory literature. In particular, it indicated nontrivial errors in the proof of \cref{lemma_reading} and suggested a simplifying fix, which the proof now reflects. An LLM was also instructed to extensively search for known results resembling \cref{rigidity}. Rather amusingly, the only comparable results were found in social choice theory \cite[Proposition~2, p.~384 Theorem~5, p.~386]{Bubboloni2014Anonymous}, although they are not directly comparable due to population sample hypotheses.

\newpage

\section{Choice, cohomology, and torsors}\label{section2}

We work in $\ZF$. Define a \newterm{choice problem} as any surjection of sets $p:Y \twoheadrightarrow X$. If the base $X$ is provided, then we may call this a \textit{choice problem over $X$}. We would like to say that \textit{solutions} to $p$ are its sections, but this would immediately exclude other important ``types" of solutions to $p$ (e.g. the fiberwise choice of a finite subset, ordering, or divisor). The basic observation is that most types of solutions, including literal solutions, occur as sections to torsors.

\begin{defn}
    A \newterm{right $G$-torsor over $X$} is a surjection
    $T\twoheadrightarrow X$ with a fiber-preserving right $G$-action that is free and transitive on each fiber. A morphism of $G$-torsors is a $G$-equivariant map commuting with the projections. A torsor is \newterm{trivial} if it is isomorphic to $X \times G \xrightarrow{\pi_1} X$ with action $(x,g)h = (x,gh)$.
\end{defn}

\begin{notation}
    We shall often say that a map $S \to T$ is \textit{over $X$} if it commutes with implicit maps $S \to X$ and $T \to X$, i.e. preserves fibers.
\end{notation}

\begin{notation}
    When we define a function on $X$ by a rule $x \mapsto f_x$, we mean that $f_x$ is uniquely determined by $x$ and the data already fixed, so no choices are made.
\end{notation}

\begin{prop}\label{theentirepaper}
    A $G$-torsor $T$ is trivial if and only if it admits a section.
\end{prop}

\begin{proof}
    Provided an isomorphism $T \cong X \times G$, we may transport the section $x \mapsto (x,1)$ to exhibit a section. Conversely, a section $s:X \to T$ determines an isomorphism $X \times G \simarrow T$ by $(x,g) \mapsto s(x)g$.
\end{proof}

\begin{defn}
    We write $\newterm{H^1(X;G)}$ for the set of isomorphism classes of $G$-torsors over $X$. It is naturally pointed by the trivial torsor. 
\end{defn}

\begin{defn}
    Let $F$ denote the free group functor. Associated to a choice problem $p: Y \twoheadrightarrow X$, we define its \newterm{choice torsor} as the $\ker(Fp)$-torsor
    \[
        X \times_{FX} FY = \{ (x,w) \in X \times FY : Fp(w) = [x] \} \longrightarrow X.
    \]
    We define the \newterm{choice class} of $p$ as the cohomology class $c_p \defeq [X \times_{FX} FY] \in H^1(X; \ker(Fp))$.
\end{defn}

\begin{remark}
    The sections of this torsor are the answer to an algebraic question: rather than try to split $p$ directly, what is provided by a splitting of the induced map on free groups $Fp : FY \to FX$? Generally, one can furnish torsors to answer questions of this type by a lifting construction, as we will carry out for $\Z p : \Z Y \to \Z X$ momentarily. In this case, by a \textit{reduced word argument} leveraging the ordering on free words, we find that splitting $Fp$ suffices to split $p$.
\end{remark}

\begin{prop}\label{choice_detects}
    Let $p: Y \twoheadrightarrow X$ be a choice problem. The following are equivalent.

    \begin{enumerate}
        \item $p$ admits a section.
        \item $Fp$ admits a homomorphic section.
        \item The choice class $c_p \in H^1(X; \ker(Fp))$ vanishes.
    \end{enumerate}
\end{prop}

\begin{proof}
    It is clear that \condimp{1}{2} and a section $s$ to $Fp$ furnishes a section to $X \times_{FX} FY \to X$ via $x \mapsto (x,s(x))$, whence \condimp{2}{3}. To see \condiff{1}{3}, we shall exhibit a retract diagram over $X$
    \[
        Y \xrightarrow{i} X \times_{FX} FY \xrightarrow{\pi} Y.
    \]
    For this, define $i$ as $i(y) = (p(y),[y])$ and define $\pi(x,w)$ as the first letter of $w \in FY$ that is in $p^{-1}(x)$ having positive exponent. This must exist because $Fp(w) = [x]$ and only letters of $w$ lying in $p^{-1}(x)$ contribute to the exponent of $[x]$. Moreover, it does not invoke choice because the letters of a free word are ordered. It is clear that this is a retract diagram over $X$, hence a section $X \to Y$ exists if and only if a section $X \to X \times_{FX} FY$ exists. The latter is equivalent to $c_p = *$ by \cref{theentirepaper}, thus \condiff{1}{3}. 
\end{proof}

\begin{remark}
    The reduced word argument is due to \cite[Theorem~1, Proof~B]{Blass1983Cohomology}.
\end{remark}

\subsection{Linear choice.}\label{subsec_linearchoice}

Given a choice problem $p: Y \twoheadrightarrow X$, we next construct a linearization $\alpha_p$ of the choice class $c_p$. As with the choice class, this will have an interpretation via both torsors (hence, a certain type of choice problem associated to $p$) and an algebraic splitting problem.

\begin{defn}\label{defn_choice_class}
    Let $\Z$ denote the free abelian group functor. Associated to a choice problem $p: Y \twoheadrightarrow X$, we define its \newterm{linear choice torsor} as the $\ker(\Z p)$-torsor
    \[
        X \times_{\Z X} \Z Y = \{ (x,w) \in X \times \Z Y : \Z p(w) = [x] \} \longrightarrow X.
    \]
    We define the \newterm{linear choice class} of $p$ as the cohomology class $\alpha_p \defeq [X \times_{\Z X} \Z Y] \in H^1(X; \ker( \Z p))$.
\end{defn}

\begin{con}\label{pushforward}
    Let $f:G \to H$ be a homomorphism and let $T$ be a $G$-torsor over $X$. The quotient $f_*T \defeq (T \times H)/\big((tg,h) \sim (t,f(g)h)\big)$ with right $H$-action $[t,h]h' = [t,hh']$ defines a right $H$-torsor over $X$. It is characterized up to isomorphism as the $H$-torsor receiving a map $\varphi$ from $T$ over $X$ with $\varphi(tg) = \varphi(t)f(g)$. Given such a map $\varphi : T \to T'$, an isomorphism $f_*T \cong T'$ is given by $[t,h] \mapsto \varphi(t)h$. On isomorphism classes, this induces a natural \newterm{change of coefficients} map $f_*:H^1(X;G) \to H^1(X;H)$.
\end{con}

\begin{prop}\label{linearization_push}
    Let $p: Y \twoheadrightarrow X$ be a choice problem. The abelianization $FY \to \Z Y$ restricts to a homomorphism $A:\ker( F p) \to \ker( \Z p)$ and we have $A_* c_p = \alpha_p$.
\end{prop}

\begin{remark}\label{rem_dont_call_it_abelianization}
    We caution against calling $\alpha_p$ the abelianization of $c_p$. Abelianizing the coefficients of $c_p$ produces a class $a_p \in H^1(X; \ker(Fp)^\mathrm{ab})$, and this coefficient group is not equal to $\ker(\Z p)$ in general. There is a natural comparison $\ker(Fp)^\mathrm{ab} \to \ker( \Z p)$, changing coefficients by which takes $a_p$ to $\alpha_p$, but this is not injective even for $p$ the two-fold cover of one point. We shall clarify the situation categorically in forthcoming work unnecessary here.
\end{remark}

\begin{defn}
    Let $p:Y \twoheadrightarrow X$ be a choice problem. A \newterm{divisor} on the fiber $p^{-1}(x)$ is an element $D = \sum n_y[y]$ of $\Z p^{-1}(x)$ and its \newterm{degree} is $\deg(D) = \sum n_y$. The \newterm{degree one divisor bundle} of $p$ is the choice problem
    \[
        \Div^1_p \defeq \bigcoprod_{x \in X} \{ D \in \Z p^{-1} (x) : \deg(D) = 1\} \twoheadrightarrow X. 
    \]
\end{defn}

\begin{prop}\label{linear_detects}
    Let $p : Y \twoheadrightarrow X$ be a choice problem. The following are equivalent.
    \begin{enumerate}
        \itemsep0em
        \item $\Div^1_p \twoheadrightarrow X$ admits a section, i.e. there exists a family of degree one integral divisors on the fibers of $p$.
        \item $\Z p$ admits a homomorphic section.
        \item $\alpha_p \in H^1(X; \ker( \Z p))$ vanishes.
    \end{enumerate}
\end{prop}

\begin{proof}
    To see \condimp{1}{2}, regard a divisor $D$ on $p^{-1}(x)$ as an element of $\Z Y$ by extending by zero so that $\Z p(D) = \deg(D)[x]$. Given a family as in $(1)$, we have $\Z p(D_x) = [x]$ and $[x] \mapsto D_x$ extends to a homomorphic section of $\Z p$ by freeness. To see \condimp{2}{3}, observe that a section $s$ to $\Z p$ furnishes a section to $X \times_{\Z X} \Z Y \to X$ via $x \mapsto (x,s[x])$. This suffices by \cref{theentirepaper}. 
    
    To see \condiff{1}{3}, we shall exhibit a retract diagram over $X$
    \[
        \Div^1_p \xrightarrow{i} X \times_{\Z X} \Z Y \xrightarrow{\pi} \Div^1_p.
    \]
    For this, extend by zero to define $i(x,D) = (x,D)$ and define $\pi(x,E) = (x,E\rvert_{p^{-1}(x)})$. The restriction has degree one because $\Z p(E) = [x]$ and only the terms of $E$ lying in $p^{-1}(x)$ contribute to the coefficient of $[x]$ in $\Z p(E)$. It is clear that this is a retract diagram over $X$, hence a section $X \to \Div^1_p$ exists if and only if a section $X \to X \times_{\Z X} \Z Y$ exists. By \cref{theentirepaper}, the latter is equivalent to $\alpha_p = 0$.
\end{proof}

\begin{remark}\label{rem_reduced_word_foreshadowing}
    The proofs of \cref{choice_detects} and \cref{linear_detects} differ in one place. A word in $FY$ remembers the order of its letters, so the retraction $\pi$ can read off a point of $Y$. An element of $\Z Y$ has forgotten this order, and the best available retraction lands in $\Div^1_p$ rather than $Y$. But observe that we have not taken \textit{full} advantage of this ordering, rather we have only taken the first letter; we will upgrade this argument (\cref{lemma_reading}) to prove \cref{thm_NS}.
\end{remark}

\begin{remark}
    The proposition says that $\alpha_p$ represents the choice problem $\Div^1_p \twoheadrightarrow X$. From each divisor $D_x \in \Z p^{-1}(x)$ is definable its \textit{positive support}
    \[
        \mathrm{supp}^+(D_x) = \{ y \in p^{-1}(x) : D_x(y) > 0\},
    \]
    which must be finite and nonempty because divisors are finitely-supported and we must have $\Z p (D_x) = [x]$. Thus, $\alpha_p$ witnesses the choice of \textit{certain} finite nonempty subsets of each fiber, as observed in \cite[pp.~263]{Blass1983Cohomology}. This does not mean every finite subset arises this way, nor does it preclude the choice of a single point.
\end{remark}

\begin{example}\label{2foldexample}
    Suppose that $p$ is a 2-to-1 map and $\alpha_p = 0$. By \cref{linear_detects}, we may choose a degree one integral divisor on each two-element fiber, which necessarily has the form $D_x = k[a] + (1-k)[b]$. Because $\deg(D) = 1$, exactly one point has a positive coefficient. We may therefore witness a section to $p$ by $x \mapsto \mathrm{supp}^+(D_x)$, whence $c_p = 0$.
\end{example}

\begin{example}\label{5foldexample}
    Suppose that $A \to \N$ and $B \to \N$ are 3-to-1 and 2-to-1 maps, respectively, and consider $p:A \sqcup B \to \N$. We may form the canonical family of degree one integral divisors $(\sum_{A_x} [a] - \sum_{B_x} [b])_{x \in \N}$, whence $\alpha_p = 0$. However, $p$ need not have a section: such would furnish a choice from either countably many 2-element sets or 3-element sets, or both, and these are nontrivial choice assertions. It is consistent with $\ZF$ that some such $p$ has $c_p \neq 0$.
\end{example}

\subsection{Implicated choice.}\label{subsec_implicated_choice}

Associated to a choice problem $p:Y \twoheadrightarrow X$, we have considered two cohomology classes $c_p$ and $\alpha_p$. The choice class $c_p$ detects a solution to $p$, while $\alpha_p$ detects solutions to a different choice problem, namely the bundle of degree one integral divisors

\[
    q: \Div^1_p =\bigcoprod_{x \in X} \{ D \in \Z p^{-1}(x) : \deg(D) = 1 \} \twoheadrightarrow X.
\]

A solution $s$ to $p$ fashions a solution to $q$ via $x \mapsto [s(x)]$. Said differently, there is a tautological map $Y \to \Div^1_p$ over $X$ given by $y \mapsto (p(y),[y])$ which one may regard as a rule for translating any solution of $p$ into a solution of $q$. This moves us toward the general business of discerning which choice problems are \textit{implicated} by a given one.

\begin{defn}\label{implicated_def}
    Let $p:Y \twoheadrightarrow X$ and $q:Z \twoheadrightarrow X$ be choice problems over $X$. We say that $q$ is \newterm{implicated} by $p$ if there exists a map $Y \to Z$ over $X$. We may denote this relation $p \implicates q$ and say that $p$ and $q$ are \newterm{equivalent} if each is implicated by the other.
\end{defn}

\begin{remark}
    We point out $p \implicates q$ is stronger than the statement ``$q$ has a section if $p$ does." Namely, it restricts to subsets: the same map $Y \to Z$ translates sections of $p$ over any subset of $X$ into sections of $q$ over that subset. If the axiom of $X$-indexed choice holds, then any two choice problems over $X$ are equivalent, hence the relation is only interesting in the absence of choice.
\end{remark}

\begin{prop}
    We document the following elementary facts about the implication relation $p \implicates q$ among choice problems.
    \begin{enumerate}
        \itemsep0em
        \item The relation $p \implicates q$ is reflexive and transitive.
        \item A choice problem $p: Y \twoheadrightarrow X$ is solvable if and only if it is equivalent to $\id_X:X \to X$.
        \item If $Y' \subseteq Y$ is a subset with $p(Y') = X$, then the inclusion shows $p\rvert_{Y'} \implicates p$.
        \item A retract diagram $Y \to Z \to Y$ over $X$ exhibits $p$ and $q$ as equivalent.
    \end{enumerate}
\end{prop}

\begin{defn}\label{represents}
    Let $T \to X$ be a $G$-torsor with class $\tau \in H^1(X;G)$. We say that $\tau$ \newterm{represents} a choice problem $q$ over $X$ if $T \to X$ and $q$ are equivalent.
\end{defn}

\begin{remark}
    This is well-defined because isomorphic torsors are equivalent.
\end{remark}

\begin{prop}\label{classes_represent}
    Let $p:Y \twoheadrightarrow X$ be a choice problem.
    \begin{enumerate}
        \itemsep0em
        \item The choice class $c_p$ represents $p$.
        \item The linear choice class $\alpha_p$ represents $\Div^1_p \twoheadrightarrow X$.
    \end{enumerate}
\end{prop}

\begin{proof}
    These are the retract diagrams over $X$ constructed in the proofs of \cref{choice_detects} and \cref{linear_detects}.
\end{proof}

Implicated problems are readily produced by changing coefficients.

\begin{lemma}\label{coefficients_implicate}
    Let $f:G \to H$ be a homomorphism and let $T$ be a $G$-torsor over $X$ with class $\tau$. Then $T \implicates f_*T$. Consequently, if $\tau$ represents $q$ and $f_*\tau$ represents $q'$, then $q \implicates q'$.
\end{lemma}

\begin{proof}
    The map $T \to f_*T$ of \cref{pushforward} is given by $t \mapsto [t,1]$ and is a map over $X$. The second claim follows by transitivity.
\end{proof}

\begin{example}
    By \cref{linearization_push} we have $A_*c_p = \alpha_p$, hence $p \implicates \Div^1_p$. Unwinding the proofs, the map obtained is the tautological one $y \mapsto (p(y),[y])$.
\end{example}

Particularly important classical choice principles arises via rationalizing or localizing coefficients.

\begin{defn}\label{multiple-choice-def}
    Let $p:Y \twoheadrightarrow X$ be a choice problem. We define its \newterm{multiple choice problem} as
    \[
        \mathrm{MC}_p \defeq \coprod_{x \in X} \{ S \subseteq p^{-1}(x) :S  \text{ is finite and nonempty} \} \twoheadrightarrow X.
    \]
    Let $\Q$ denote the free $\Q$-vector space functor. The \newterm{rational choice class} $\alpha_p \otimes \Q \in H^1(X;\ker(\Q p))$ is the class of the $\ker(\Q p)$-torsor $X \times_{\Q X} \Q Y \to X$.
\end{defn}

\begin{prop}\label{rational_detects}
    Let $p:Y \twoheadrightarrow X$ be a choice problem and denote by $i :\ker(\Z p) \to \ker(\Q p)$ the inclusion. Then we have
    \begin{enumerate}
        \item $i_*\alpha_p = \alpha_p \otimes \Q$, and
        \item The rational choice class $\alpha_p \otimes \Q$ represents $\mathrm{MC}_p \twoheadrightarrow X$. In particular, it vanishes if and only if one may choose a finite nonempty subset of each fiber of $p$.
    \end{enumerate}
\end{prop}

\begin{proof}
    The inclusion $\Z Y \subseteq \Q Y$ restricts to a map $X \times_{\Z X} \Z Y \to X \times_{\Q X} \Q Y$ over $X$ which is $i$-equivariant, so $(1)$ follows by \cref{pushforward}. For $(2)$, we exhibit maps over $X$ in both directions. First, send $(x,E) \in X \times_{\Q X} \Q Y$ to the positive support of $E\rvert_{p^{-1}(x)}$. As in the proof of \cref{linear_detects}, the coefficients of $E\rvert_{p^{-1}(x)}$ sum to one, so this support is a finite nonempty subset of $p^{-1}(x)$. In the other direction, send a finite nonempty subset $S \subseteq p^{-1}(x)$ to its average
    \[
        \left( x, \frac{1}{|S|}\sum_{y \in S}[y] \right).
    \]
    This lies in $X \times_{\Q X} \Q Y$ because $\Q p$ sends the average to $[x]$.
\end{proof}

\begin{prop}\label{local_detects}
    Let $\ell$ be a prime. The class $\alpha_p \otimes \Z_{(\ell)}$ of the torsor $X \times_{\Z_{(\ell)} X} \Z_{(\ell)} Y$ represents the problem of choosing, in each fiber of $p$, a finite subset whose size is coprime to $\ell$.
\end{prop}
\begin{proof}   
    A finite subset $S$ of size prime to $\ell$ maps to its average as $1/|S| \in \Z_{(\ell)}$. Conversely, let $E$ have coefficients in $\Z_{(\ell)}$ summing to $1$ on $p^{-1}(x)$. For each nonzero value $v$, let $L_v$ be the set of points with coefficient $v$. Then $\sum_v v \cdot |L_v| = 1 \notin \ell \cdot \Z_{(\ell)}$, hence some $|L_v|$ is prime to $\ell$. We may then take $L_v$ for the largest such $v$.
\end{proof}

\begin{remark}
    The term \textit{rational} refers to the coefficients of $\alpha_p \otimes \Q$. Because $\ker(\Z p)$ is abelian, $H^1(X;\ker(\Z p))$ acquires an abelian group structure under fiberwise sum of torsors, and $\alpha_p \otimes \Q$ should not be conflated with its image in $H^1(X; \ker(\Z p)) \otimes \Q$. By \cref{rational_detects}, the former detects a choice of divisors of positive degree. On the other hand, the latter vanishes if $N_* \alpha_p$ vanishes for some $N$, which is equivalent to the choice of a family of degree $N$ divisors, a much stronger condition.
\end{remark}

\begin{remark}\label{remark_mcasgroupcohomology}
    The proof of \cref{rational_detects} is a transfer argument and suggests an interesting approach to multiple choice problems. In the cohomology of a finite group $G$, restriction along $H \leq G$ followed by transfer induces multiplication by $[G:H]$. This forces its positive degree cohomology to vanish rationally. Moreover, its $\ell$-primary part is detected on a Sylow $\ell$-subgroup. In our situation, we may imagine a finite nonempty subset $S$ of a fiber of $p$ as acting as a subgroup of finite index, where $|S|$ is the index and the average over $S$ is the transfer. The analogy correctly predicts that the image of $\alpha_p$ under $\ker (\Z p) \to \ker(\Z p) \otimes \Z_{(\ell)}$ vanishes if one may choose a finite subset of size coprime to $\ell$. One then asks for a choice-theoretic interpretation of the finer statements, i.e. a Sylow theory for the finite subsets of the fibers of $p$. Classical independence proofs build models from permutation groups, and one expects torsors to be governed by the cohomology of these groups. Computations to this effect appear in \cite{Blass1983Cohomology}.
\end{remark}

We have previously reasoned \textit{ad hoc} that a solution to $p$ induces one to $\Div^1_p$, that a solution to $\Div^1_p$ induces one to $\mathrm{MC}_p$, and that these are not generally reversible. We can now express this precisely.

\begin{cor}\label{ladder}
    For every choice problem $p:Y \twoheadrightarrow X$, we have
    \[
        p \implicates \Div^1_p \implicates \mathrm{MC}_p.
    \]
    In particular, if $c_p$ is trivial then $\alpha_p = 0$, and if $\alpha_p = 0$ then $\alpha_p \otimes \Q = 0$.
\end{cor}

\begin{example}\label{ladder_goes_one_way}
    Our prior examples differentiate these choice problems.
    \begin{enumerate}
        \item If $p$ is 2-to-1, then positive support defines a map $\Div^1_p \to Y$ over $X$ (\cref{2foldexample}), so $p$ and $\Div^1_p$ are equivalent.
        
        \item If every fiber of $p$ is finite, then $x \mapsto p^{-1}(x)$ is a section of $\mathrm{MC}_p$, so $\alpha_p \otimes \Q = 0$. If moreover $p$ is 2-to-1 and has no section, then $\Div^1_p$ has no section by $(1)$. In this case, $\mathrm{MC}_p$ does not implicate $\Div^1_p$, and $\alpha_p \neq 0$ while $\alpha_p \otimes \Q = 0$.
        
        \item Let $p:A \sqcup B \to \N$ be as in \cref{5foldexample}, so that $\Div^1_p$ has a section. Whenever $p$ has no section, $\Div^1_p$ does not implicate $p$, and $\alpha_p = 0$ while $c_p$ is nontrivial.
    \end{enumerate}
\end{example}

On the other hand, we point out that in the presence of an affine structure on fibers, divisors can be evaluated to actual points. This is sufficient for $\alpha_p$ to detect solutions.

\begin{prop}\label{affine}
    Let $A$ be an abelian group and suppose that $p:T \twoheadrightarrow X$ is an $A$-torsor. Then $\mathrm{Div}^1_p \implicates p$, and in particular $\alpha_p = 0$ implies $c_p = 0$.
\end{prop}

\begin{proof}
    We seek to exhibit a map $f: \Div^1_p \to T$ over $X$. For any two $t,t' \in p^{-1}(x)$, there is a unique $t'-t \in A$ such that $t+(t'-t) = t'$. Given a degree one divisor $D = \sum n_i[t_i]$ on the fiber $p^{-1}(x)$ and $t \in p^{-1}(x)$, we define
    \[
        f(t,D) \defeq t + \sum_{i}n_i(t_i-t) \in p^{-1}(x).
    \]
    Observe that because $\sum n_i = 1$, this point is independent of the choice of $t$. This then defines a map $\Div^1_p \to T$ over $X$, whence the claim.
\end{proof}

\newpage

\section{Abelian cohomology detects choice}\label{section3}

It is proven twice in \cite{Blass1983Cohomology} that for a given set $X$, the first cohomology $H^1(X;G)$ vanishes for every group $G$ if and only if the axiom of $X$-indexed choice is true. The nontrivial direction is to assume cohomological vanishing and derive choice, and both of Blass's arguments rely on nonabelian coefficient groups. They are necessary to make the \textit{reduced word argument}, as essentially captured in the proof of \cref{choice_detects}: given a choice problem $p: Y \twoheadrightarrow X$, the vanishing of the nonabelian cohomology class $c_p \in H^1(X; \ker(Fp))$ chooses for each $x$ a word $w$ on $FY$ lifting $[x]$, and the ordering upon that word allows one to select a point above $x$. If one instead assumes only $\alpha_p \in H^1(X; \ker( \Z p))$ vanishes, there is no available ordered word on the points above $x$.

\vspace{7pt}

What \textit{is} provided by $\alpha_p$ vanishing, however, is a family of degree one integral divisors $(D_x \in \Z p^{-1}(x))_{x \in X}$ by \cref{linear_detects}. With it, we may form the nonempty finite subsets $\mathrm{supp}^+(D_x) \subseteq p^{-1}(x)$ and consider a new choice problem, namely the \textit{frame bundle}

\begin{equation}\label{framebundledef}
    q: \coprod_{x \in X} \mathrm{Enum}(\mathrm{supp}^+(D_x)) \twoheadrightarrow X.
\end{equation}

Each fiber consists of enumerations of the finite set $\mathrm{supp}^+(D_x)$, i.e. bijections from the linearly ordered set $\{ 1,2, \dots, |\mathrm{supp}^+(D_x)| \}$ to $\mathrm{supp}^+(D_x)$. A section to $q$ would specify an order on each $\mathrm{supp}^+(D_x)$, and by forming either minima or maxima, a section to $p$. 

\vspace{7pt}

In \cref{5foldexample}, the class $\alpha_p$ vanishes while $c_p$ need not, and for this we will find responsible the symmetries of the divisors on the fibers of $p$: a divisor fixed by a group of permutations is constant on its orbits, and orbits of the coprime sizes $3$ and $2$ allow degree one. Frame bundles lack this kind of symmetry, since permutations of a finite set act freely on its enumerations, and we will deduce that $\alpha_q = 0$ implies $c_q = 0$, rendering $p$ solvable.

\begin{theorem}\label{thmabeliandetection}
    Let $X$ be a set. The following are equivalent.
    \begin{enumerate}
        \item The axiom of $X$-indexed choice is true.
        \item $H^1(X;A) = 0$ for every abelian group $A$.
        \item The free abelian group $\Z[X]$ is projective.
    \end{enumerate}
\end{theorem}

\begin{proof}[Proof using \cref{coro-frames_split}]
    The axiom of $X$-indexed choice provides a section to every torsor over $X$, thus implying $H^1(X;G) = 0$ for any group $G$ by \cref{theentirepaper}. It also implies that $\Z[X]$ is projective, as for any surjection $\pi : B \twoheadrightarrow C$ and homomorphism $g : \Z[X] \to C$, we may choose $b_x \in \pi^{-1}(g[x])$ for each $x \in X$ and extend $[x] \mapsto b_x$ to a lift of $g$ by freeness.

    \vspace{5pt}

    Conversely, we will show that (1) follows when $\alpha_p = 0$ for every choice problem $p$ over $X$. Assuming (2), the latter condition is immediate. Assuming (3), the identity of $\Z[X]$ lifts along the surjection $\Z p$, so $\Z p$ admits a homomorphic section and $\alpha_p = 0$ by \cref{linear_detects}.

    \vspace{5pt}

    It remains to show that if every $\alpha_p$ vanishes, then (1) holds. Since $\alpha_p=0$, by \cref{linear_detects} we may choose a family of degree one integral divisors $(D_x \in \Z p^{-1}(x))_{X}$. Provided this family, we define $q$ as in \cref{framebundledef}. Since $\alpha_q = 0$, \cref{coro-frames_split} implies that $c_q = 0$. This allows for a choice of enumerations $(f_x \in \mathrm{Enum}(\mathrm{supp}^+(D_x)))_X$, whence $x \mapsto f_x(1)$ defines a section to $p$.
\end{proof}

\begin{remark}\label{rem_blass_countable_choice}
    Assuming countable choice, Blass proved that $(2) \Rightarrow (1)$ in \cite{Blass1983Cohomology} and $(3) \Rightarrow (1)$ in the first part of the proof of \cite[Theorem~7.7]{Blass1979Injectivity}. Our frame bundle argument removes the need to assume countable choice.
\end{remark}
    
\subsection{Symmetries of divisors.}\label{subsec_symmetries}

We would like to determine a section to $p$ from a family of degree one divisors $(D_x)_X$ without further choices. Provided the $D_x$, we can define the symmetries of the fiber preserving $D_x$, producing exactly a \textit{reduction of structure group} of its frame bundle. We defer a general development of this notion in relation to choice problems to forthcoming work, as we are only interested in the simplest case, but we observe that in the finitary situation of \cref{2foldexample} and \cref{5foldexample}, this perspective precisely explains how symmetries of divisors obstruct sections.

\begin{prop}\label{prop_reduction}
    Let $p : Y \twoheadrightarrow X$ be a choice problem whose every fiber has $n$ elements. Then $p$ admits a section if and only if the $\Sigma_n$-torsor of frames
    \[
        \mathrm{Fr}(p)=\coprod_{x \in X} \mathrm{Enum}(p^{-1}(x)) \twoheadrightarrow X
    \]
    admits a reduction of structure group to a subgroup $H \leq \Sigma_n$ which fixes a point of $[n]$. Here $\Sigma_n$ is the group of permutations of $[n] = \{1, \dots, n\}$ acting on frames by $f \mapsto f \circ \tau$, and a reduction of structure group to $H$ is a subset $P \subseteq \mathrm{Fr}(p)$ whose every fiber $P_x$ is a single orbit of $H$.
\end{prop}

\begin{proof}
    Let $P$ be such a reduction, thus some $i \in [n]$ is fixed by $H$. Any two frames $f, g \in P_x$ satisfy $g = f \circ h$ for some $h \in H$, hence $g(i) = f(h(i)) = f(i)$. Then $s(x) = f(i)$ does not depend on the frame $f$ and furnishes a section to $p$. Conversely, suppose as given section $s$ to $p$. Let $H \leq \Sigma_n$ denote the subgroup of permutations fixing $1 \in [n]$ and let $P_x$ be the set of frames $f \in \mathrm{Enum}(p^{-1}(x))$ such that $f(1) = s(x)$. We have $P_x$ nonempty as the fiber has $n$ elements, so given $f, g \in P_x$, we have $(f^{-1} \circ g)(1) = 1$, whence $P_x$ is a single orbit of $H$.
\end{proof}

\begin{example}
    In \cref{2foldexample}, listing each fiber in order of decreasing coefficient is a reduction of structure group to the trivial group, and the section provided by \cref{prop_reduction} is the positive support. In \cref{5foldexample}, the frames listing $A_x$ before $B_x$ form a reduction to $\Sigma_3 \times \Sigma_2 \leq \Sigma_5$, which fixes no point of $[5]$. In other words, the available degree one divisors do not reduce the structure group far enough for \cref{prop_reduction} to apply.
\end{example}

We are interested in divisors on the frame bundle of a family of finite sets. Degree conditions here heavily restrict the symmetries of the divisors, thus greatly reducing the structure group.

\begin{lemma}\label{lemma_actiondivisor}
    Let $H$ be a finite group and let $S$ be a free $H$-set. If there exists $D \in \Z S$ such that $h_*D = D$ for every $h \in H$, then $|H|$ divides $\deg(D)$. In particular, if $\deg(D) = 1$, then $H$ is trivial.
\end{lemma}

\begin{proof}
    Invariance says that $D$ is constant on each orbit of $H$. Orbit-stabilizer then implies $|H|$ divides $\mathrm{deg}(D)$.
\end{proof}

For a finite set $S$, the group $\mathrm{Sym}(S)$ acts freely on $\mathrm{Enum}(S)$ by $f \mapsto \sigma \circ f$, so \cref{lemma_actiondivisor} prevents nontrivial subgroups of $\mathrm{Sym}(S)$ from fixing a degree one divisor on $\mathrm{Enum}(S)$. The following construction turns this into a canonical enumeration of $S$.

\begin{notation}
    We write $\Sigma_n = \mathrm{Sym}([n])$ to denote the symmetric group acting on the \textit{ordered} set with $n$ elements. This group is canonically ordered by demanding $\tau < \tau'$ when $(\tau(1), \tau(2), \dots , \tau(n)) < (\tau'(1), \tau'(2), \dots , \tau'(n))$ lexicographically.
\end{notation}

\begin{con}\label{print}
    Let $S$ be a finite set of size $n$. Given a divisor $D$ on $\mathrm{Enum}(S)$, we define the \textit{$D$-print} of $f \in \mathrm{Enum}(S)$ as the tuple
    \[
        P_D(f) = (D(f \circ \tau_1), D(f \circ \tau_2), \dots , D(f \circ \tau_{n!})) \in \Z^{n!}.
    \]
    In words, the $i$-th entry is the coefficient of $D$ at $f \circ \tau_i$. This defines the \newterm{printer} of $D$
    \[
        P_D : \mathrm{Enum}(S) \to \Z^{n!}.
    \]
\end{con}

\begin{lemma}\label{rigidity}
    Let $S$ be a finite set and let $D$ be a divisor on $\mathrm{Enum}(S)$. If $\deg(D) = 1$, then its printer $P_D$ is injective. In particular, there is a unique $f_D \in \mathrm{Enum}(S)$ of minimal print $P_D(f_D)$.
\end{lemma}

\begin{proof}
    Assume that $P_D(f) = P_D(g)$. It suffices to prove that $f \circ g^{-1} = \id_S$. The assumption says that $D(f \circ \tau) = D(g \circ \tau)$ for every $\tau \in \Sigma_n$. Let $h \in \mathrm{Enum}(S)$ be arbitrary and write $k = g^{-1} \circ h \in \Sigma_n$. Then we have
    \[
        D((f \circ g^{-1}) \circ h) = D(f \circ k ) = D(g \circ k) = D(h).
    \]
    Since the coefficient of $(f \circ g^{-1})_*D$ at $(f \circ g^{-1}) \circ h$ is $D(h)$ by definition and $h$ is arbitrary, this says that $(f \circ g^{-1})_*D = D$. Thus, $D$ is fixed by the cyclic group $\langle f \circ g^{-1} \rangle \leq \mathrm{Sym}(S)$, which is trivial by \cref{lemma_actiondivisor} because $\deg(D) = 1$.
\end{proof}

\begin{cor}\label{coro-frames_split}
    Let $(S_x)_{x \in X}$ be a family of finite sets with frame bundle $q : \coprod_{x \in X} \mathrm{Enum}(S_x) \twoheadrightarrow X$. If $\alpha_q = 0$, then $q$ admits a section.
\end{cor}

\begin{proof}
    By \cref{linear_detects}, the vanishing of $\alpha_q$ provides a section $x \mapsto E_x$ of $\Div^1_q$, so that each $E_x$ is a degree one divisor on $\mathrm{Enum}(S_x)$. By \cref{rigidity}, each $E_x$ determines a unique enumeration $f_{E_x}$ of $S_x$. Our section to $q$ is $x \mapsto (x,f_{E_x})$.
\end{proof}


\newpage

\section{Nielsen-Schreier implies the axiom of choice}\label{section4}

Let $p: Y \twoheadrightarrow X$ be a choice problem. Recall the \textit{reduced word argument} governing how $c_p$ detects a solution to $p$: a reduced word $w \in FY$ lifting $[x]$ has a unique first letter of positive exponent within $p^{-1}(x)$, so we may pick that letter uniformly in $x$. Our main idea in this section is to take greater advantage of the ordering on words, ultimately obtaining a divisor rather than a single letter. However, choosing a word to read above $x$ is itself a choice. We will instead only read a basis provided by Nielsen-Schreier and extend to a homomorphism to $\Z Y$. For $y \in p^{-1}(x)$, the value on $yty^{-1}$ will lie over $[x]$, but cannot depend on $y$ because any two $yty^{-1}$ and $y'ty'^{-1}$ are conjugate. The outcome is a section of the linear choice torsor of $p$. Thus, the Nielsen-Schreier theorem kills $\alpha_p$, and abelian detection finishes the job.

\begin{theorem}\label{thm_NS}
    Over $\ZF$, the following are equivalent.
    \begin{enumerate}
        \itemsep0em
        \item The axiom of choice is true.
        \item Every subgroup of a free group is free.
        \item For every set $X$ and every abelian group $A$, we have $H^1(X;A) = 0$.
    \end{enumerate}
\end{theorem}

\begin{proof}[Proof using \cref{prop_bases_split}]
    The implication \condimp{1}{2} is classical and the equivalence \condiff{1}{3} is \cref{thmabeliandetection}. We will prove \condimp{2}{3}. For this, recall (\cref{affine}) that an abelian torsor $p$ is trivial if $\alpha_p = 0$. \cref{prop_bases_split} will prove that if there exists a basis of a certain subgroup $\ker(\Z p \circ \varepsilon) \leq F(Y \sqcup \{t \})$, then $\alpha_p = 0$.
\end{proof}

\subsection{Reading words.}

We will use a free variable $t$ to ``read" words in a manner analogous to \cref{choice_detects}. Precisely, for each $w \in F(Y \sqcup \{t \})$, we will define $R(w) \in \Z Y$ to record, upon each instance of $t$, the truncation of $w$ at $t$. For this, let $\varepsilon : F(Y \sqcup \{ t \}) \to \Z Y$ denote the homomorphism extending $y \mapsto y$ and $t \mapsto 0$. For each word $w = a_1a_2\dots a_n$, define the \newterm{reading function} by
\[
    R(w) \defeq \sum_{ \{ j:a_j = t\}}\varepsilon(a_1a_2\dots a_{j-1}) - \sum_{ \{ j:a_j = t^{-1}\}} \varepsilon(a_1a_2 \dots a_{j-1}) \in \Z Y.
\]

For example, $R(ty) = 0$, $R(yy't) = [y]+[y']$, and $R(ytytyt^{-1}) = [y]+  2[y] -3[y] = 0$. Note that insertions or deletions of $yy^{-1}$ in a word $w \in F(Y \sqcup \{t\})$  do not change $R(w)$, insertions or deletions of $tt^{-1}$ result in a change by $\varepsilon(u)-\varepsilon(u) = 0$, and likewise for their inverses, so this is well-defined. We will use $R$ to define a homomorphic section to $\Z p$. For this, we must determine where $\Z p \circ R$ is a homomorphism, and also find words whose readings lie over $[x]$.

\begin{lemma}\label{lemma_reading}
    Let $p: Y \twoheadrightarrow X$ be a choice problem. The reading function $R: F(Y \sqcup \{ t \}) \to \Z Y$ satisfies the following.
    \begin{enumerate}
        \itemsep0em
        \item The restriction $\Z p \circ R : \ker(\Z p \circ \varepsilon) \to \Z X$ is a homomorphism.
        \item For every $y \in Y$, we have $R(yty^{-1}) = [y]$.
    \end{enumerate}
\end{lemma}

\begin{proof}
    Property (2) is an immediate calculation from the definition. For (1), denote by $v_t: F(Y \sqcup \{t\}) \to \Z$ the homomorphism given by $y \mapsto 0$ and $t \mapsto 1$. For a given $u,w \in F(Y \sqcup \{t \})$, observe that reading $R(uw)$ records, upon encountering each $t^{\pm 1}$ in $u$, the same summand as in $R(u)$, and upon encountering each $t^{\pm 1}$ in $w$, the same summand as in $R(w)$ plus $ \pm \varepsilon(u)$. That is to say,
    \[
        R(uw) = R(u) + R(w) + v_t(w) \cdot \varepsilon(u).
    \]
    In particular, if $u \in \ker(\Z p \circ \varepsilon)$, then $(\Z p \circ R)(uw) = (\Z p \circ R)(u) + (\Z p \circ R)(w)$, which is what we wanted to show.
\end{proof}

One should keep in mind the following diagram. 

\[\begin{tikzcd}
	&& {\Z Y} \\
	\\
	{\ker(\Z p \circ \varepsilon)} && {\Z X}
	\arrow["{\Z p}", from=1-3, to=3-3]
	\arrow[dashed, from=3-1, to=1-3]
	\arrow["{\Z p \circ R}"', from=3-1, to=3-3]
\end{tikzcd}\]

Suppose as given a homomorphism $\phi: \ker(\Z p \circ \varepsilon) \to \Z Y$ making the diagram commute. Then for any $y,y' \in p^{-1}(x)$, the words $yty^{-1},y'ty'^{-1} \in \ker(\Z p \circ \varepsilon)$ are conjugate in $\mathrm{ker}(\Z p \circ \epsilon)$, whence $\phi(yty^{-1}) = \phi(y'ty'^{-1})$. Moreover, by property (2) of \cref{lemma_reading}, we have $(\Z p \circ \phi)(yty^{-1}) = (\Z p \circ R)(yty^{-1}) = [p(y)]$. Thus, $ x \mapsto [\phi(yty^{-1})]$ where $y$ is some point of $p^{-1}(x)$, defines a function $s : X \to \Z Y$ such that $(\Z p \circ s)(x) = [x]$. This extends to a homomorphic section to $\Z p $ by freeness.

\vspace{7pt}

On the other hand, the reading function $R$ is not a homomorphism, but the lemma says that the composite arrow is a homomorphism. Given $y,y' \in p^{-1}(x)$, we have $R(yty^{-1}) = [y]$ and $R(y'ty'^{-1}) = [y']$, so we cannot extract a choiceless section as we did from the homomorphic lift $\phi$. The troubles would be assuaged by a basis of $\ker(\Z p \circ \varepsilon)$ to extend $R$ across.

\begin{prop}\label{prop_bases_split}
    Let $p : Y \twoheadrightarrow X$ be a choice problem. A basis of $\ker(\Z p \circ \varepsilon)$ determines a homomorphic section of $\Z p$. In particular, if $\ker(\Z p \circ \varepsilon)$ is free, then $\alpha_p = 0$.
\end{prop}

\begin{proof}
    Let $B$ denote a basis of $\ker(\Z p \circ \varepsilon)$ and define the homomorphism $f : \ker(\Z p \circ \varepsilon) \to \Z Y$ via $f(b) = R(b)$. Since $\Z p \circ f$ and $\Z p \circ R$ are homomorphisms $\ker(\Z p \circ \varepsilon) \to \Z X$ coinciding on $B$, they are equal. Noting that $yty^{-1} \in \ker(\Z p \circ \varepsilon)$, we may compute
    \[
        \Z p (f(yty^{-1})) = \Z p (R(yty^{-1})) = \Z p ([y]) = [p(y)].
    \]
    We would like to show that $y \mapsto f(yty^{-1})$ is constant on the fibers of $p$. For this, suppose $p(y) = p(y')$. This implies $y' y^{-1}$ is in $\ker(\Z p \circ \varepsilon)$ because $\Z p (\varepsilon(y' y^{-1})) = [p(y')] - [p(y)] = 0$. Moreover,
    \[
        f(y'ty'^{-1}) = f(y' y^{-1}) + f(yty^{-1}) - f(y' y^{-1}) = f(yty^{-1}).
    \]
    Thus, $y \mapsto f(yty^{-1})$ is constant on the fibers of $p$. As $p$ is surjective, there is a unique extension $s : X \to \Z Y$ satisfying $s(p(y)) = f(yty^{-1})$, and it is clear that $\Z p (s(x)) = [x]$. By freeness, $[x] \mapsto s(x)$ extends to a homomorphic section of $\Z p$. The last claim follows by \cref{linear_detects}.
\end{proof}

\begin{remark}\label{rem_ns}
    We used less than what the full Nielsen-Schreier theorem provides. Namely, we only need bases of subgroups of the form $\ker(\Z p \circ \varepsilon)$, which are kernels of surjections from free groups onto free abelian groups. We also did not reference atoms, so this holds in $\mathsf{ZFA}$.
\end{remark}

\newpage

\bibliography{bibliography}

\end{document}